\documentclass[11pt]{amsart}

\usepackage{amsmath}
\usepackage{amsfonts}
\usepackage{amssymb}
\usepackage{latexsym}
\usepackage{upref}
\usepackage{graphicx}
\usepackage[american]{babel}
\usepackage[babel, final]{microtype}
\usepackage{caption}
\usepackage{subcaption}
\usepackage{pinlabel}
\usepackage{enumerate}
\usepackage{url}
\usepackage[dvipsnames]{xcolor}
\usepackage{hyperref}
\hypersetup{hidelinks}

\def\ob{\mathfrak{ob}}
\def\hom{\mathfrak{hom}}
\def\C{\mathcal{C}}
\def\id{\mathit{id}}
\def\Tight{\mathit{Tight}}
\newcommand{\Tspace}{\mathsf T}
\newcommand{\Ftwo}{\mathbb F_2}

\DeclareMathOperator{\Cont}{\mathit{Cont}}

\newtheorem{theorem}{Theorem}[section]

\newtheorem{corollary}{Corollary}[section]

\newtheorem{lemma}{Lemma}[section]
\newtheorem{remark}{Remark}[section]
\newtheorem{definition}{Definition}[section]

\begin{document}

\title{Partial gluing in contact category}

\author{Tanushree Shah}
\address{}
\email{\href{mailto:tanushrees@cmi.ac.in}{tanushreebshah@gmail.com}}


\begin{abstract}
We reformulate Honda's gluing theorem as a tensor product over the contact category, under the incompressibility and irreducibility hypotheses of that theorem. We give the corresponding state criterion for tightness of contact annulus sums and apply it to knot exteriors.
\end{abstract}

\maketitle

\section{Introduction}
Let $M=M^L\cup_F M^R$ be a partial gluing along a convex surface $F$, with fixed gluing map and compatible collared boundary data. We use the contact category $\C(F,\Lambda)$, where $\Lambda$ is the set of endpoints of the dividing set on $F$. Its objects are embedded dividing sets and its morphism spaces are generated over $\Ftwo$ by tight contact structures on $F\times I$. Composition is stacking, with an overtwisted result set equal to zero. Bypass attachments and weak identity morphisms generate the contact layers \cite{HT}.

Fix the dividing data $\Delta^L$ and $\Delta^R$ on the boundary faces complementary to $F$. For an interface dividing set $\gamma$, let
\[
 T^L_\gamma=\Ftwo\langle\Tight(M^L;\Delta^L,\gamma)\rangle,
 \qquad
 T^R_\gamma=\Ftwo\langle\Tight(M^R;\Delta^R,\gamma)\rangle.
\]
Here $\Tight$ denotes isotopy classes relative to the prescribed boundary germs. The right interface is interpreted using the orientation-reversing gluing identification; the positive and negative regions are interchanged. Gluing a contact layer gives actions of opposite variance on $T^L$ and $T^R$. Their tensor product is the quotient by the layer-transfer relations, defined in Section~\ref{2}.

\begin{theorem}\label{main-intro}
Let $M$ be a compact oriented irreducible $3$-manifold, and let $F\subset M$ be a properly embedded separating incompressible surface. Fix a tight boundary dividing set $\Gamma_{\partial M}$ and compatible boundary germs. If $\partial F\ne\varnothing$, assume that $\partial F$ is Legendrian and $t(c,F)<0$ for every component $c\subset\partial F$. With the corresponding prepared cutting and gluing data, the gluing map
\[
 \doublecup\colon
 T^L\otimes_{\C(F,\Lambda)}T^R
 \longrightarrow
 \Ftwo\langle\Tight(M,\Gamma_{\partial M})\rangle
\]
is an isomorphism of vector spaces.
\end{theorem}

This is a linear reformulation of Honda's gluing/classification theorem \cite[Theorem~3.5]{Hon02}. We recall the contact category and the gluing conventions in Section~\ref{2}. In Section~\ref{3} we prove the tensor product statement by transferring layers between cutting states. Section~\ref{4} gives the annular state criterion for knot exteriors.

\subsection*{Acknowledgements}
Some of this work was completed while the author was an ESI Fellow in Vienna, Austria and would like to thank Austrian Science Fund (FWF) P 34318. Author would like to thank Vera V\'{e}rtesi and Rima Chatterjee for all the discussion we had.
\textbf{AI Statement:} ChatGPT 6.2 Sol was used while writing the paper to check grammar, typos, Latex errors.

\section{Background}\label{2}
Our ambient $3$-manifolds are oriented. For the rest of the paper, we assume the reader is familiar with the basics of contact topology and convex surface theory at the level of \cite{etcontact}.
Contact structures are positive and cooriented. We fix invariant contact collars whenever we glue, and all contact isotopies are relative to the prescribed boundary germs. For partial gluing we fix the sharpening and rounding convention of \cite[Section~2.1]{MV}: the dividing endpoints on adjacent faces interleave along a Legendrian corner. The induced twist on the rounded dividing set is included in the gluing data. We use the collared contact gluing of \cite[Proposition~2.8]{LV} with these data fixed.

\subsection{Contact categories}
Here we briefly recall the categories $\Cont(\Sigma)$, $\mathcal{C}(\Sigma)$ where $\Sigma$ is a collared surface with $\epsilon>0$ small. For details and notation, we refer the reader to \cite{HT}.

\subsubsection{The category $\Cont(\Sigma)$}
The objects of the category $\Cont(\Sigma)$ are dividing sets $\Gamma$ on $\Sigma$. Note that the orientation on $\Gamma$ is induced by the orientation of $R_+(\Gamma)$. The collection of objects in this category will be denoted as $\ob(\Cont(\Sigma))$.
Objects are embedded dividing sets, rather than their isotopy classes.

For dividing sets $\Gamma$ and $\Gamma'$, the morphisms $\hom_{\Cont(\Sigma)}(\Gamma,\Gamma')$ are homotopy classes of contact structures $\eta$ on $\Sigma\times[0,1]$ with convex boundary
\[
 \partial(\Sigma\times[0,1])=\Sigma_1\cup(-\Sigma_0)
\]
and dividing sets $-\Gamma$ and $\Gamma'$ on the incoming and outgoing boundaries. The structures extend to invariant collars of the two ends. Homotopies are paths through contact structures satisfying these collar conditions.

For simplicity of notation in the following, we will simply write $\eta$ to mean its entire homotopy class $[\eta]$. Composition of morphisms $[\eta_1]\in \hom_{\Cont(\Sigma)}(\Gamma,\Gamma')$ and $[\eta_2]\in \hom_{\Cont(\Sigma)}(\Gamma',\Gamma'')$ is taken by picking representative contact structures in $[\eta_1]$ on $\Sigma\times[0,1]$ and in $[\eta_2]$ on $\Sigma\times[1,2]$ that glue along $\Sigma_1$.
The representatives are chosen to agree on the specified collars.

The identity morphism $\Gamma\xrightarrow{\id}\Gamma$ is the homotopy class of the $I$-invariant contact structure on $\Sigma\times[0,1]$.
A weak identity morphism from $\Gamma$ to $\Gamma'$ is defined to be a contact structure $\eta$ such that there exists a contact vector field $X$ for $\eta$ that is transverse to all $\Sigma_t=\Sigma\times\{t\}$, thus each level set $\Sigma_t$ is convex. This means that each level has a dividing set, and thus weak identity morphism can be thought of as an isotopy of the dividing set.

\begin{remark}
We retain weak identity morphisms throughout. They are isomorphisms, but a loop of dividing sets need not give the identity relative to the boundary. In particular, the torus case is relevant to the application in Section~\ref{4}. The space of embedded dividing sets of a fixed isotopy type, rather than the space of parametrized embeddings of their components, is the space used here.
\end{remark}

Every morphism in $\hom_{\Cont(\Sigma)}(\Gamma_0,\Gamma_1)$ can be written as a composition of bypass attachments and weak identity morphisms \cite{HT}.
The full subcategory $\Cont(\Sigma,i)$ consists of the objects satisfying $\chi(R_+(\Gamma))-\chi(R_-(\Gamma))=i$. These give the Euler-class components of $\Cont(\Sigma)$.

\subsubsection{Zero objects and zero morphisms}
We call a dividing set with an overtwisted neighbourhood a ``zero object'' of $\Cont(\Sigma)$. Giroux's criterion is applied on each connected component of $\Sigma$: a tight neighbourhood requires a single dividing curve on every sphere component and no contractible dividing curve on any other component.

A ``zero morphism'' of $\Cont(\Sigma)$ is a homotopy class of overtwisted contact structures. These morphisms are not all identified in $\Cont(\Sigma)$. Homotopy here means a path through contact structures; the formal homotopy classes of plane fields appearing in the overtwisted classification \cite{eliashbergovertwist} are separate data.

The category $\C(\Sigma)$ has the same objects as $\Cont(\Sigma)$, and
\[
 \hom_{\C(\Sigma)}(\Gamma,\Gamma')
 =\Ftwo\langle\Tight(\hom_{\Cont(\Sigma)}(\Gamma,\Gamma'))\rangle.
\]
Composition is induced by gluing and extended bilinearly. An overtwisted composition is zero. Thus all overtwisted morphisms between fixed objects are identified with the zero vector, and dividing sets with overtwisted neighbourhoods become zero objects in $\C(\Sigma)$.

\subsection{\texorpdfstring{The categories $\Cont(F,\Lambda)$ and $\C(F,\Lambda)$}{The categories Cont(F,Lambda) and C(F,Lambda)}}
Let $F$ be a compact oriented surface with boundary, and let $\Lambda\subset\partial F$ be a finite set of oriented marked points dividing each boundary component into alternating positive and negative intervals. Choose a set $\bar\Lambda$ containing one point in each interval of $\partial F\setminus\Lambda$, with the collar convention of \cite[Section~2.2.7]{HT}.

\begin{definition}
The objects of $\Cont(F,\Lambda)$ are dividing sets $\Gamma$ on $F$ with endpoint set $\Lambda$, such that the signs on $\partial F\setminus\Lambda$ agree with the regions of $F\setminus\Gamma$.
A morphism $\Gamma\xrightarrow{\eta}\Gamma'$ is a homotopy class of contact structures on $F\times[0,1]$ inducing $\Gamma$ and $\Gamma'$ at the two ends and $\bar\Lambda\times[0,1]$ on the vertical boundary, with the prescribed collars and corner rounding. Homotopies preserve these boundary data.
\end{definition}

\begin{definition}
The contact category
\[
 \C(F,\Lambda)=\bigsqcup_{i\in\mathbb Z}\C(F,\Lambda,i)
\]
has the same objects as $\Cont(F,\Lambda)$. The index $i$ is $\chi(R_+(\Gamma))-\chi(R_-(\Gamma))$, and
\[
 \hom_{\C(F,\Lambda,i)}(\Gamma,\Gamma')
 =\Ftwo\langle\Tight(\hom_{\Cont(F,\Lambda,i)}(\Gamma,\Gamma'))\rangle.
\]
Composition is stacking, extended bilinearly, with overtwisted compositions set equal to zero.
\end{definition}

\subsubsection{Dualities}
Reversing the surface orientation and exchanging the positive and negative regions gives canonical equivalences
\[
 \Cont(-\Sigma,i)\simeq\Cont(\Sigma,-i)^{op},
 \qquad
 \C(-\Sigma,i)\simeq\C(\Sigma,-i)^{op}.
\]
For a surface with boundary the corresponding equivalences are
\[
 \Cont(-F,-\Lambda,i)\simeq\Cont(F,\Lambda,-i)^{op},
 \qquad
 \C(-F,-\Lambda,i)\simeq\C(F,\Lambda,-i)^{op}.
\]
The dividing set $\Gamma$ is sent to $-\Gamma$.

\subsection{Gluing theorems}
We fix the action and tensor product conventions, and then state the partial gluing theorem in this language.

\subsubsection{Action of a category on a set}
Let $\C$ be a small category and let $a:S\to\ob(\C)$ be an anchor map. Write $S_u=a^{-1}(u)$. An action assigns to each $h:u\to v$ a function $\phi_h:S_u\to S_v$, with $\phi_{\id_u}=\id_{S_u}$ and $\phi_{h\circ g}=\phi_h\circ\phi_g$. The associated action category has objects $S$ and
\[
 \hom_{S\rtimes\C}(s,t)
 =\{h:a(s)\to a(t)\mid\phi_h(s)=t\}.
\]
The target of a morphism is determined by $s$ and $h$. An action of opposite variance is defined using $\C^{op}$. For a linear category we instead use linear actions on a family of vector spaces indexed by its objects.

\subsubsection{Contact structures with boundary marking}
Let $M$ have convex boundary $\Sigma$. For each embedded dividing set $\Gamma$ fix a compatible boundary germ, and let $\Cont(M,\Gamma)$ be the set of isotopy classes of contact structures relative to that germ. Put
\[
 \Cont(M,\Sigma)=\bigsqcup_\Gamma\Cont(M,\Gamma).
\]
Its anchor sends a class in the $\Gamma$-fiber to $\Gamma$. A layer $\eta\in\hom_{\Cont(\Sigma)}(\Gamma,\Gamma')$ gives a map
\[
 \phi_\eta:\Cont(M,\Gamma)\longrightarrow\Cont(M,\Gamma'),
 \qquad \xi\longmapsto\xi\cup_\Sigma\eta.
\]
This is the covariant action given by gluing on the right. Gluing on the other side gives the opposite variance. The chosen boundary marking is part of the data defining each fiber.

\subsubsection{\texorpdfstring{$\Tight(M,\Gamma)$ and $\Tspace(M,\Gamma)$}{Tight(M,Gamma) and T(M,Gamma)}}
Let $\Tight(M,\Gamma)$ be the subset of tight classes in $\Cont(M,\Gamma)$ and put
\[
 \Tspace(M,\Gamma)=\Ftwo\langle\Tight(M,\Gamma)\rangle.
\]
A tight class is sent under gluing to its glued class if the result is tight, and to $0$ otherwise. Extending linearly gives an action of $\C(\Sigma)$. An overtwisted piece represents the zero vector, not an additional basis element. If one uses pointed sets instead, a zero must be specified in each boundary fiber and the underlying pointed category must replace the linear category.

\subsubsection{Gluing theorem of Honda}
Let $M=M^L\cup_\Sigma M^R$ be a gluing along a separating convex surface. Fix the gluing map and the exterior boundary germ. A state consists of a dividing set $\gamma$ on $\Sigma$ and compatible contact structures $\xi^L,\xi^R$ on the two cut pieces. It is potentially allowable if both cut structures are tight. A state transition peels an actual bypass layer from one piece and reattaches it to the other, starting from a potentially allowable state. Write $\mathcal G$ for the resulting state graph. A state is allowable if every state in its connected component is potentially allowable; write $\mathcal G_0$ for the union of these allowable components.

If $M$ is compact, oriented and irreducible and $\Sigma$ is incompressible, Honda's gluing/classification theorem \cite[Theorem~3.5]{Hon02} identifies $\Tight(M,\Gamma_{\partial M})$ with $\pi_0(\mathcal G_0)$. The same theorem applies to a properly embedded cutting surface with Legendrian boundary of negative twisting on every boundary component. In particular, tightness of the cut pieces alone does not imply that the state is allowable.

\subsubsection{Partial boundary actions}
Let $F\subset\Sigma=\partial M$ be a subsurface, and prepare a Legendrian corner along $\partial F$. Fix the complementary boundary dividing data $\Delta$, the endpoint set $\Lambda$ on the $F$-face, and the contact collars. For each dividing set $\gamma$ on $F$ with endpoints $\Lambda$, let $\Cont(M;\Delta,\gamma)$ consist of the classes with these marked boundary data. The anchor for the interface action is $\gamma$, with $\Delta$ held fixed.

Following \cite{MV}, write $\xi\doublecup\eta$ for the prepared partial gluing of a class $\xi$ with a layer
\[
 \eta\in\hom_{\Cont(F,\Lambda)}(\gamma,\gamma').
\]
The new interface dividing set is $\gamma'$. The complementary data remain $\Delta$; the rounded dividing set is determined using the fixed corner convention. Define
\[
 \Tspace(M;\Delta,\gamma)=\Ftwo\langle\Tight(M;\Delta,\gamma)\rangle
\]
and extend this action linearly, with an overtwisted result set equal to zero. For the left piece write $T^L_\gamma=\Tspace(M^L;\Delta^L,\gamma)$, and for the right piece write $T^R_\gamma=\Tspace(M^R;\Delta^R,\gamma)$, using the orientation-reversing interface identification on the right. These families have actions of opposite variance.

\subsubsection{Partial gluing theorem of Honda}
Let $F\hookrightarrow\Sigma^L$ and $-F\hookrightarrow\Sigma^R$ be the boundary faces to be glued. Let $\Gamma^L$ and $\Gamma^R$ be the dividing sets on $\Sigma^L$ and $\Sigma^R$, respectively. Assume that every component of $\partial F$ intersects the boundary dividing sets transversely and nontrivially and that the interface dividing sets agree under the gluing map. Sharpen along $\partial F$ using the fixed corner convention and glue. The resulting manifold is $M=M^L\cup_F M^R$, and
\[
 \partial M=
 (\Sigma^L\setminus\operatorname{int}F)
 \cup_{\partial F}
 (\Sigma^R\setminus\operatorname{int}F),
\]
followed by rounding. Its dividing set $\Gamma_{\partial M}$ is the rounded gluing of the complementary dividing data, including the twist prescribed by sharpening.

Define the tensor product of the two families to be the coend
\begin{equation}\label{eq:coend}
 T^L\otimes_{\C(F,\Lambda)}T^R
 :=
 \left(\bigoplus_\gamma T^L_\gamma\otimes_{\Ftwo}T^R_\gamma\right)
 \Big/\left\langle
 (x\doublecup\eta)\otimes y-x\otimes(\eta\doublecup y)
 \right\rangle,
\end{equation}
where $x\in T^L_\gamma$, $y\in T^R_{\gamma'}$ and $\eta\in\hom_{\C(F,\Lambda)}(\gamma,\gamma')$. Thus the two representatives differ by transferring the same contact layer between the two pieces. Any tensor with an overtwisted factor is zero.

\begin{theorem}\label{mainn}
Let $M$ be a compact oriented irreducible $3$-manifold, and let $F\subset M$ be a properly embedded separating incompressible surface. Fix a tight boundary dividing set $\Gamma_{\partial M}$ and compatible boundary germs. If $\partial F\ne\varnothing$, assume that $\partial F$ is Legendrian and $t(c,F)<0$ for every component $c\subset\partial F$. Use the corresponding prepared cutting and gluing data. Then the map
\[
 \doublecup\colon
 T^L\otimes_{\C(F,\Lambda)}T^R
 \longrightarrow\Tspace(M,\Gamma_{\partial M}),
\]
which sends a compatible tight pair to its glued class if tight and to $0$ otherwise, is an isomorphism of vector spaces.
\end{theorem}

This is the linear form of \cite[Theorem~3.5]{Hon02}. The proof in Section~\ref{3} identifies states with isotopic tight gluings and shows that a state with overtwisted gluing is zero in the coend.

\section{Gluing states}\label{3}
We use the boundary markings and gluing conventions of Section~\ref{2}. An elementary transfer is a move
\begin{equation}\label{eq:transfer}
 (\zeta^L\doublecup\eta,\zeta^R)
 \longleftrightarrow
 (\zeta^L,\eta\doublecup\zeta^R),
\end{equation}
where $\eta$ is a bypass layer or a weak identity layer and all interface data match. Both states have the same glued contact structure.

\begin{lemma}\label{lem:bypass-decomposition}
Let $(\xi_0^L,\xi_0^R)$ and $(\xi_1^L,\xi_1^R)$ be compatible states whose glued contact structures on $M=M^L\cup_F M^R$ are tight and isotopic relative to the exterior boundary germ. Then the two states are related by a finite sequence of elementary transfers and isotopies of the pieces. Every intermediate cut-open contact structure is tight.
\end{lemma}

\begin{proof}
Write $\xi_i=\xi_i^L\doublecup\xi_i^R$. Choose an isotopy from $\xi_0$ to $\xi_1$, fixed on the exterior boundary collar. By Gray stability there is an isotopy $g_t$ of $M$, fixed on that collar, with $g_0=\id$ and $g_1^*\xi_1=\xi_0$. Thus the second state can be viewed as the restriction of $\xi_0$ to the pieces cut out by $g_1^{-1}(F)$. The surfaces $F$ and $g_1^{-1}(F)$ are convex in $(M,\xi_0)$ and isotopic relative to their common Legendrian boundary.

Apply isotopy discretization to these two surfaces \cite[Lemma~3.10]{Hon02}. It gives a finite sequence of convex cutting surfaces, with the prescribed markings, in which consecutive surfaces differ by crossing a bypass layer or by a convex isotopy. Subdivide the convex isotopies into weak identity layers: a contact vector field transverse to one surface remains transverse to sufficiently nearby surfaces, and compactness gives a finite subdivision. Retain the markings throughout.

For a step in which the surface moves into the left piece, let $\eta$ be the layer crossed, let $\zeta^L$ be the remaining left piece, and let $\zeta^R$ be the right piece before the move. The two states are exactly the two sides of \eqref{eq:transfer}. A move into the right piece gives the reverse relation. Each layer is the contact structure on an actual region of $(M,\xi_0)$, and every cut piece is a submanifold of this tight manifold. Hence the layers and the cut pieces are tight. Associativity of the prepared gluing identifies both total gluings with $\xi_0$. Composing the finitely many transfers, and using the markings induced by $g_t$, gives the two original states.
\end{proof}

\subsection{Proof of Theorem~\ref{mainn}}
\begin{proof}
Write $Q=T^L\otimes_{\C(F,\Lambda)}T^R$. Send a compatible pair of tight structures to the isotopy class of its gluing if the gluing is tight, and to $0$ otherwise. This map respects \eqref{eq:coend}, since the two total gluings are the same contact structure. If one of the cut pieces becomes overtwisted, the total gluing is overtwisted as well. The map is surjective: a tight structure on $M$ can be cut along a convex representative of $F$, and its restrictions are tight.

Two generators with isotopic tight gluings are equal in $Q$ by Lemma~\ref{lem:bypass-decomposition}. It remains to show that a generator with overtwisted gluing is zero in $Q$. The overtwisted-disk part of Honda's gluing argument \cite[Sections~3.2.1-3.2.2]{Hon02}, under the hypotheses of the theorem, gives a finite sequence of transfers ending with an overtwisted cut piece. Stop at the first such state. Before this step the donating piece is tight, so the transferred bypass layer is tight. Relation~\eqref{eq:coend} identifies the preceding state with a tensor having an overtwisted factor, hence with $0$. The preceding transfers identify the original generator with the same zero element.

The direct sum in \eqref{eq:coend} has basis given by compatible tight pairs, and its relations identify two basis vectors or kill one. By the preceding arguments, they identify exactly the pairs with the same tight gluing and kill all pairs with overtwisted gluing. The quotient basis is therefore indexed by $\Tight(M,\Gamma_{\partial M})$, proving injectivity.
\end{proof}

\section{Application: Annulus sum and knot complements}\label{4}
Suppose $M^L$ and $M^R$ are compact $3$-manifolds with torus boundary. Gluing along meridional annuli $A_1\subset\partial M^L$ and $A_2\subset\partial M^R$ gives a manifold $M=M^L\cup_A M^R$ with torus boundary. Write $E(K)=Y\setminus\operatorname{int}\nu(K)$ for the compact exterior of a knot $K\subset Y$. If $M^L=E(K^L)$ and $M^R=E(K^R)$ are knot exteriors in $S^3$, the meridional annulus sum is diffeomorphic to $E(K^L\#K^R)$.

For contact knot exteriors, use their induced contact structures and fix compatible meridional annuli, collars, and corner data. Assume that this contact annulus sum is identified with the exterior of the prescribed contact connected sum. A knot in an overtwisted contact manifold is non-loose when the induced contact structure on its exterior is tight.

\begin{corollary}\label{cor:annulus}
Let $K^L$ and $K^R$ be non-loose Legendrian or transverse knots, and assume that the annular decomposition of their prescribed contact connected-sum exterior satisfies the hypotheses of Theorem~\ref{mainn}. Then $K^L\#K^R$ is non-loose if and only if its annular gluing state is allowable. In particular, it is non-loose if its state admits no nontrivial bypass transfer, up to weak identity morphisms.
\end{corollary}

\begin{proof}
The induced structures on the two exteriors are tight, so the initial state is potentially allowable. Honda's gluing criterion identifies tightness of the glued exterior with allowability of this state. If there is no nontrivial transfer, its state component modulo weak identities consists of the initial potentially allowable state. The conclusion follows from the definition of non-looseness.A
\end{proof}

\end{document}